\documentclass[11pt,a4paper]{article}
\usepackage[T1]{fontenc}
\usepackage{mathpazo}
\usepackage{amsmath,amssymb,amsthm,mathtools}
\usepackage[margin=30mm]{geometry}
\usepackage{microtype}
\usepackage{xcolor}
\usepackage[colorlinks=true,linkcolor=blue!45!black,citecolor=blue!45!black,urlcolor=blue!45!black]{hyperref}
\usepackage{enumitem}
\newenvironment{acknowledgements}
{\section*{Acknowledgements}}
{}
\allowdisplaybreaks[2]
\setlist[enumerate]{leftmargin=*,label=(\roman*),itemsep=2pt}
\newtheorem{theorem}{Theorem}[section]
\newtheorem{proposition}[theorem]{Proposition}
\newtheorem{lemma}[theorem]{Lemma}
\newtheorem{corollary}[theorem]{Corollary}
\newtheorem{conjecture}[theorem]{Conjecture}
\theoremstyle{definition}
\newtheorem{definition}[theorem]{Definition}
\newtheorem{example}[theorem]{Example}
\theoremstyle{remark}
\newtheorem{remark}[theorem]{Remark}
\newcommand{\C}{\mathbb C}
\newcommand{\N}{\mathbb N}
\newcommand{\T}{\mathbb T}
\newcommand{\F}{\mathbb F}
\newcommand{\U}{\mathcal U}
\newcommand{\B}{\mathcal B}
\newcommand{\tr}{\operatorname{tr}}
\newcommand{\Tr}{\operatorname{Tr}}
\newcommand{\Ext}{\operatorname{Ext}}
\newcommand{\id}{\operatorname{id}}
\newcommand{\red}{\mathrm{red}}
\newcommand{\rdstar}{\mathop{*}_{\mathrm{red}}}
\newcommand{\norm}[1]{\left\|#1\right\|}
\newcommand{\keywords}[1]{%
    \noindent\textbf{Keywords.} #1
}

\newcommand{\subjclass}[2][]{%
    \par\noindent
    \textbf{2020 Mathematics Subject Classification.}
    \if\relax\detokenize{#1}\relax
    \else
        \textbf{Primary:} #1.
    \fi
    \textbf{Secondary:} #2.
    \par
}
\title{Strong Convergence and Extension Theory\\ of Reduced Brown Algebras}
\author{Amudhan Krishnaswamy-Usha and Malay Mandal}
\date{}
\hypersetup{pdftitle={Strong Convergence and Extension Theory of Reduced Brown Algebras},pdfauthor={Amudhan Krishnaswamy-Usha and Malay Mandal}}
\begin{document}
\maketitle
\begin{abstract}
\noindent We study finite-dimensional approximations and strong convergence in
reduced Brown algebras. A strongly convergent block-Haar random matrix
model yields the MF property. For $n\geq2$, we show that the
Brown--Douglas--Fillmore extension semigroup of the reduced Brown
algebra is not a group. We extend these conclusions to reduced quantum
homomorphism algebras under suitable assumptions on the tracial source.
Using a Weyl-unitary realization and uniform rapid decay estimates,
we strengthen Baraquin's convergence in $*$-distribution of the traces
of powers of the defining unitary matrix to strong convergence. We
also obtain exact formulas for the reduced norms of these traces.
Finally, we bound the rate at which the norms of polynomials in these
traces converge.
\end{abstract}

 
\subjclass[46L54, 46L53]{46L05, 46L09, 60B20}

\section{Introduction}

The interaction between random matrices and operator algebras has led to important advances in the study of finite-dimensional approximations, operator norms, and extension theory. The theory of $C^*$-algebra extensions is closely connected to $K$-theory, representation theory, and the structural properties of operator algebras~\cite{BDF}. Let $\mathcal A$ be a separable unital $C^*$-algebra. The Brown--Douglas--Fillmore extension semigroup $\Ext(\mathcal A)$ is studied through extensions of $\mathcal A$ by the compact operators, or equivalently through their associated Busby maps into the Calkin algebra
\[
\mathcal Q(\mathcal H)
=
\mathcal B(\mathcal H)/\mathcal K(\mathcal H),
\]
where $\mathcal H$ is an infinite-dimensional separable Hilbert space. The semigroup operation is induced by direct sums of extensions. A fundamental theorem of Choi and Effros states that
$\Ext(\mathcal A)$ is a group whenever $\mathcal A$ is nuclear~\cite{CE}. A striking example in the nonnuclear setting is due to Haagerup and Thorbj\o rnsen, who proved, using random matrices, that $\Ext(C_r^*(\F_2))$ is not a group \cite{HT}. Strong asymptotic freeness, as developed further by Collins and Male \cite{CM}, provides a powerful method for constructing norm-controlled matrix approximations; such techniques have since been applied to many problems involving operator norms, spectra and finite-dimensional approximation \cite{Par,ParT,vH,CasC}.

\vspace{0.2cm}
\noindent We consider the universal unital $C^*$-algebra $\U_n^{nc}$ introduced by Brown \cite{Brown}, generated by the entries of a unitary matrix of size $n$. McClanahan \cite{McC} identified this algebra with the relative commutant of $M_n(\C)$ in $M_n(\C)*C(\T)$. Its reduced version with respect to the normalized matrix trace and Haar measure on the circle, denoted by $\U^{nc}_{n,\red}$ and called the \emph{reduced Brown algebra} in this paper, carries the free Haar trace studied by C\'ebron and Ulrich \cite{CU}. More generally, Fima, Mandal and Patri \cite{FMP} investigated reduced quantum homomorphism algebras and obtained results concerning exactness, simplicity, uniqueness of trace and the associated von Neumann algebras.

\vspace{0.2cm}
\noindent There are two distinct asymptotic problems associated with these algebras. For a fixed $n$, one can approximate the $n^2$ generators by the $d\times d$ blocks of a Haar-distributed unitary matrix of size $nd$, as $d\to\infty$. On the other hand, as $n\to\infty$, one can study the distributions and norms of the unnormalized matrix traces
\[
 X_{n,p}=\chi\big((u^{(n)})^p\big),\qquad p\geq 1,
\]
where $u^{(n)}$ is the defining matrix and $\chi$ denotes the sum of diagonal entries, not a scalar-valued tracial state. Baraquin \cite[Theorem 3.1]{Bar} proved joint convergence in $*$-distribution of $(X_{n,p})_{p\geq1}$ to a free family of standard circular elements. Convergence of moments, however, does not by itself imply convergence of operator norms.

\vspace{0.2cm}
\noindent For the first problem, we apply the strong asymptotic freeness theorem of Collins and Male \cite{CM} directly to deterministic matrix units and a Haar unitary. We obtain a concrete strongly convergent block-matrix approximation of the reduced Brown generators and an explicit MF embedding. Combined with the structural results of Fima, Mandal and Patri \cite{FMP}, this implies that the reduced Brown algebra is not quasidiagonal and its BDF extension semigroup is not a group for $n\geq2$. The MF property itself is already known: $\U^{nc}_{n,\red}$ is a $C^*$-subalgebra of $M_n(\C)\rdstar C(\T)$, which is MF by a theorem of Hadwin, Li, Shen and Wang on reduced free products of AH algebras \cite[Theorem 3.3.3]{HLSW}, and also by Robert's work on selfless $C^*$-algebras \cite[Corollary 7.3]{Rob}. The point of our argument is the explicit, strongly convergent block-Haar model; in this respect the present paper is partly expository. The matrix approximation and extension-theoretic arguments also apply to reduced quantum homomorphism algebras associated with suitable tracial sources.

\vspace{0.2cm}
\noindent For the second problem, our starting point is an exact averaging formula in the reduced free product. Let $W_1,\ldots,W_{n^2}$ be the Weyl unitaries in $M_n(\C)$ and let $z$ be the canonical Haar unitary in the other free factor. We show that the unitaries $v_j=W_jzW_j^*$ are freely independent and, under the relative commutant identification,
\[
 X_{n,p}=\frac1n\sum_{j=1}^{n^2}v_j^p .
\]
Thus, all powers are represented using the \emph{same} family of free Haar unitaries. This is an equality of operators in the ambient reduced free product, not merely an equality in distribution. The construction works more generally for a unital $C^*$-algebra equipped with a faithful tracial state. Its ingredients are known in closely related forms, which we discuss in Remark~\ref{rem:weylrefs}. In the Brown case it gives a direct proof of the finite-size cumulant identity underlying Baraquin's moment limit. Haagerup's inequality \cite{Haa} then provides a rapid decay estimate uniform in $n$ for polynomials in any fixed finite collection of the variables. By Miyagawa's criterion \cite[Proposition 3.4]{Miy}, the family converges strongly to a free family of standard circular elements. We also compute
\[
 \norm{X_{n,p}}=2\sqrt{1-n^{-2}},\qquad n\geq2,\ p\geq1,
\]
where the norm is taken in the reduced algebra.

\vspace{0.2cm}
\noindent
Strong convergence is a qualitative statement, and it is natural to ask how fast the norms converge. For random matrices, quantitative forms of strong convergence make it possible to treat polynomials with matrix coefficients whose dimension grows with the size of the matrices, a substantially stronger statement than convergence for each fixed polynomial. This is a central theme of the work of Chen, Garza-Vargas and van Handel \cite{CGV2} on the classical ensembles, where the applications include a quantitative form of Hayes' random matrix model for the Peterson--Thom conjecture. In our setting we consider only a fixed $*$-polynomial $P$ with scalar coefficients. A short argument, based on rapid decay and a comparison of moments, shows that $\norm{P(X_{n,1},\ldots,X_{n,m})}$ differs from its limit by $O(\log\log n/\log n)$. We do not expect this to be sharp: a numerical computation suggests that the true order is $1/n$ in general, which we state as a conjecture.

\vspace{0.2cm}
\noindent The paper is organized as follows. In Section~\ref{sec:model} we recall the relative commutant realization of reduced quantum homomorphism algebras and establish the Weyl-unitary averaging identity. In Section~\ref{sec:matrix} we construct strong matrix models and derive the MF and extension-theoretic results. Section~\ref{sec:circular} is devoted to uniform rapid decay, strong circular convergence and the exact finite-size norm formula. Section~\ref{sec:rates} concerns rates of convergence.

\section{Reduced quantum homomorphisms and Weyl averaging}\label{sec:model}

\subsection{The relative commutant model}

Throughout, $\tr_n=n^{-1}\Tr_n$ is the normalized scalar trace on $M_n(\C)$. Let $(A,\tau)$ be a unital $C^*$-algebra with faithful tracial state. Consider the reduced free product
\begin{equation}\label{eq:Bn}
 \B_n(A)=(M_n(\C),\tr_n)\rdstar(A,\tau),
 \qquad \omega_n=\tr_n*\tau .
\end{equation}
We regard the two free factors as unital subalgebras of $\B_n(A)$. The free product state $\omega_n$ is a faithful trace \cite{DykFaith}. Define
\begin{equation}\label{eq:comm}
 \U_{\tau,n}(A)=M_n(\C)'\cap\B_n(A),\qquad
 h_{n,\tau}=\omega_n|_{\U_{\tau,n}(A)}.
\end{equation}
By the relative commutant description of reduced quantum homomorphisms \cite[Theorem 3.3]{FMP}, this is the \emph{reduced quantum homomorphism algebra} for quantum homomorphisms from $A$ to $M_n(\C)$ associated with the states $\tau$ and $\tr_n$. Write $(e_{ij})$ for the standard matrix units in the first free factor. For $b\in\B_n(A)$ put
\[
 b_{ij}=\sum_{k=1}^n e_{ki}be_{jk},\qquad 1\leq i,j\leq n.
\]
Each $b_{ij}$ belongs to the relative commutant: for matrix units $e_{rs}$, both $e_{rs}b_{ij}$ and $b_{ij}e_{rs}$ equal $e_{ri}be_{js}$. Also
\[
 b=\sum_{i,j=1}^n e_{ij}b_{ij}.
\]
Consequently, multiplication is a canonical $*$-isomorphism
\begin{equation}\label{eq:tensor}
 M_n(\C)\otimes\U_{\tau,n}(A)\longrightarrow \B_n(A),
 \qquad e_{ij}\otimes x\longmapsto e_{ij}x.
\end{equation}
Indeed, the above formula gives the inverse on every element, and uniqueness of the coefficients follows by multiplying by matrix units and summing. Under this isomorphism the trace is $\tr_n\otimes h_{n,\tau}$. To see this, traciality implies $\omega_n(e_{ij}x)=0$ for $i\ne j$ and $\omega_n(e_{ii}x)=\omega_n(e_{jj}x)$ for all $i,j$ and $x$ in the commutant; summing over $i$ proves the assertion. The trace-preserving conditional expectation onto the relative commutant is
\begin{equation}\label{eq:E}
 E_n(b)=\frac1n\sum_{i,j=1}^n e_{ij}be_{ji}
       =\frac1n\sum_{i=1}^n b_{ii}.
\end{equation}
Under \eqref{eq:tensor}, this is $b\mapsto1\otimes(\tr_n\otimes\id)(b)$. In particular, the range of $E_n$ is identified with $\U_{\tau,n}(A)$, and $h_{n,\tau}$ is faithful.

\vspace{0.2cm}
\noindent
In the notation of \cite{FMP}, the universal algebra $\U_n(A)$ is generated by elements $\rho_{ij}(a)$, $a\in A$, such that $a\mapsto\sum_{i,j}e_{ij}\otimes\rho_{ij}(a)$ is a unital $*$-homomorphism, and its reduced version is obtained from the GNS representation of a canonical state. The isomorphism of \cite[Theorem 3.3]{FMP} is the identity on $M_n(\C)$ and sends $a\in A$ to $\sum_{i,j}e_{ij}\otimes\rho_{ij}(a)$, so the image of $\rho_{ij}(a)$ in the reduced algebra is the element $a_{ij}=\sum_k e_{ki}ae_{jk}$ defined above. For $a,b\in A$ we have
\begin{equation}\label{eq:coeff}
 (ab)_{ij}=\sum_{k=1}^n a_{ik}b_{kj},\qquad (a^*)_{ij}=(a_{ji})^*,
 \qquad \norm{a_{ij}}\leq\norm a .
\end{equation}
Moreover, $\U_{\tau, n}(A)$ is generated by the coefficients $a_{ij}$, $a\in A$: if $C$ denotes the $C^*$-algebra that they generate, then $\{\sum_{i,j}e_{ij}x_{ij}:x_{ij}\in C\}$ is a $C^*$-algebra containing $M_n(\C)$ and $A$, hence equal to $\B_n(A)$, and so $C=\U_{\tau,n}(A)$. By \eqref{eq:coeff}, linearity and continuity, it suffices to let $a$ run through a generating family of $A$.

\vspace{0.2cm}
\noindent For $A=C(\T)$, let $z\in C(\T)$ be the coordinate function, $z(\zeta)=\zeta$, and let $h_{\T}$ be integration against normalized Haar measure. Brown's universal algebra
\[
 \U_n^{nc}=C^*\big(u_{ij}: u=(u_{ij})\in M_n(\U_n^{nc})\text{ is unitary}\big)
\]
has the McClanahan identification \cite{McC} with the relative commutant in the \emph{full} free product. Passing to the reduced free product (the coefficients $z_{ij}$ generate the relative commutant, as just shown) yields the reduced Brown algebra
\begin{equation}\label{eq:brown}
 \U^{nc}_{n,\red}=\U_{n,h_{\T}}(C(\T)),\qquad
 u_{ij}^{(n)}=\sum_{k=1}^n e_{ki}ze_{jk},
 \qquad h_n=h_{n,h_{\T}}.
\end{equation}
We use $u_{ij}^{(n)}$ for the images of the universal generators. The matrix $u^{(n)}$ corresponds to $z$ under \eqref{eq:tensor}, so it is unitary. Its reduced norm is the GNS norm of the free Haar trace on the full Brown algebra \cite{CU}.

\subsection{An exact realization by free conjugates}

Index the standard basis of $\C^n$ by $k\in\mathbb Z/n\mathbb Z$. Set $\zeta_n=\exp(2\pi i/n)$ and define the unitaries
\[
 D e_k=\zeta_n^k e_k,\qquad S e_k=e_{k+1},\qquad
 W_{st}=D^sS^t\quad(0\leq s,t<n).
\]
For $n=1$, this family consists of the identity. The Weyl unitaries satisfy
\begin{equation}\label{eq:weylorth}
 \tr_n(W_{st}^*W_{s't'})=\delta_{ss'}\delta_{tt'}.
\end{equation}
Indeed, $D^sS^t$ has zero diagonal if $t\ne0$ modulo $n$; for $t=0$ its normalized trace is $n^{-1}\sum_k\zeta_n^{sk}$, which is zero unless $s=0$. The commutation relation $DS=\zeta_n SD$ gives \eqref{eq:weylorth}. They form an orthonormal basis of $M_n(\C)$ for the trace inner product.

\begin{lemma}[Weyl averaging]\label{lem:avg}
 For every $b\in\B_n(A)$,
 \[
 E_n(b)=\frac1{n^2}\sum_{s,t=0}^{n-1}W_{st}bW_{st}^* .
 \]
\end{lemma}

\begin{proof}
Put
\[
\Phi_n(b)=
\frac1{n^2}\sum_{s,t=0}^{n-1}W_{st}bW_{st}^*,
\qquad b\in\B_n(A).
\]
The Weyl commutation relations imply that
$W_{st}W_{s't'}$ is a scalar multiple of $W_{s+s',t+t'}$,
where the indices are taken modulo $n$. Since scalar factors of
modulus one disappear under conjugation, the maps
\[
\alpha_{s,t}=\operatorname{Ad}(W_{st})
\]
form an action of $(\mathbb Z/n\mathbb Z)^2$. Consequently,
\[
\alpha_{s',t'}(\Phi_n(b))
=
\frac1{n^2}\sum_{s,t=0}^{n-1}\alpha_{s'+s,t'+t}(b)
=
\Phi_n(b).
\]
Thus $\Phi_n(b)$ belongs to the fixed-point algebra of this action. An element is fixed by every $\alpha_{s,t}$ if and only if it
commutes with every $W_{st}$. Since the Weyl unitaries linearly
span $M_n(\C)$, the fixed-point algebra is exactly $\U_{\tau,n}(A)$.
Moreover, $\Phi_n(y)=y$ for every $y\in \U_{\tau,n}(A)$, and
\[
\Phi_n(yby')=y\Phi_n(b)y',
\qquad b\in\B_n(A),\quad y,y'\in \U_{\tau,n}(A).
\]
As an average of unital $*$-automorphisms, $\Phi_n$ is unital
and completely positive. Hence $\Phi_n$ is a conditional
expectation onto $\U_{\tau,n}(A)$. Traciality of $\omega_n$ gives
\[
\omega_n(\Phi_n(b))
=
\frac1{n^2}\sum_{s,t=0}^{n-1}
\omega_n(W_{st}bW_{st}^*)
=
\omega_n(b).
\]
Therefore both $E_n$ and $\Phi_n$ preserve $\omega_n$. Fix $b\in\B_n(A)$ and set $d=E_n(b)-\Phi_n(b)\in \U_{\tau,n}(A)$.
By bimodularity and preservation of $\omega_n$,
\[
\begin{aligned}
\omega_n(d^*E_n(b))
&=\omega_n(E_n(d^*b))
 =\omega_n(d^*b),\\
\omega_n(d^*\Phi_n(b))
&=\omega_n(\Phi_n(d^*b))
 =\omega_n(d^*b).
\end{aligned}
\]
Subtracting these equalities yields $\omega_n(d^*d)=0$.
Faithfulness of $\omega_n$ implies $d=0$. Thus
$E_n(b)=\Phi_n(b)$, as required.
\end{proof}

\begin{proposition}[Free Weyl conjugates]\label{prop:free}
 Enumerate the Weyl unitaries as $W_1,\ldots,W_{n^2}$. The unital subalgebras
 \[
 A_j=W_j A W_j^*\subset\B_n(A),\qquad 1\leq j\leq n^2,
 \]
 are freely independent with respect to $\omega_n$, and each map $a\mapsto W_j aW_j^*$ is trace-preserving.
\end{proposition}
\begin{proof}
Trace preservation follows from traciality of $\omega_n$. Let $r\geq1$, $a_1,\ldots,a_r\in A$ satisfy $\tau(a_i)=0$, and let $j_1,\ldots,j_r$ have $j_i\ne j_{i+1}$ for $1\leq i<r$. By cyclicity,
\begin{align*}
 &\omega_n(W_{j_1}a_1W_{j_1}^*\cdots W_{j_r}a_rW_{j_r}^*)\\
 &\quad=\omega_n\big(a_1(W_{j_1}^*W_{j_2})a_2\cdots
            (W_{j_{r-1}}^*W_{j_r})a_r(W_{j_r}^*W_{j_1})\big).
\end{align*}
All the intermediate matrix factors are centered by \eqref{eq:weylorth}. If $j_r\ne j_1$, the last matrix factor is centered as well; the displayed word alternates between centered elements of the two free factors. If $j_r=j_1$, the last factor equals $1$ and can be omitted; the remaining word still alternates. In either case its free product trace is zero, by the definition of freeness. This includes $r=1$, in which case the trace is $\tau(a_1)=0$.
\end{proof}

\begin{theorem}[Exact free-sum realization]\label{thm:weyl}
 For $a\in A$, define the centered quantum trace
 \[
 T_n(a)=n\big(E_n(a)-\tau(a)1\big)\in\U_{\tau,n}(A).
 \]
 Then, simultaneously for all $a\in A$,
 \begin{equation}\label{eq:Tfree}
 T_n(a)=\frac1n\sum_{j=1}^{n^2}W_j(a-\tau(a)1)W_j^*.
 \end{equation}
 The summands are copies from the $n^2$ freely independent subalgebras of Proposition~\ref{prop:free}. In particular, with $\kappa_r^\tau$ and $\kappa_r^{h_{n,\tau}}$ denoting free cumulants, for $r\geq2$ and any $a_1,\ldots,a_r\in A$,
 \begin{equation}\label{eq:cumgen}
 \kappa_r^{h_{n,\tau}}(T_n(a_1),\ldots,T_n(a_r))
 =n^{2-r}\kappa_r^\tau(a_1,\ldots,a_r),
 \end{equation}
 while $h_{n,\tau}(T_n(a))=0$.
\end{theorem}
\begin{proof}
Put $a^\circ=a-\tau(a)1$ and
$\iota_j(a)=W_jaW_j^*$. By Lemma~\ref{lem:avg},
\[
T_n(a)
=
nE_n(a^\circ)
=
\frac1n\sum_{j=1}^{n^2}\iota_j(a^\circ),
\]
which proves \eqref{eq:Tfree}. The same maps $\iota_j$ are
used for every $a\in A$. Each $\iota_j$ is a unital $*$-homomorphism, and traciality gives
\[
\omega_n(\iota_j(a))
=
\omega_n(W_jaW_j^*)
=
\tau(a).
\]
Thus $\iota_j$ preserves all joint moments and free cumulants.
Moreover, the subalgebras $\iota_j(A)$ are freely independent
by Proposition~\ref{prop:free}. Fix $r\geq2$ and $a_1,\ldots,a_r\in A$. Since $h_{n,\tau}$
is the restriction of $\omega_n$ to $\U_{\tau,n}(A)$,
we may compute the cumulants of the $T_n(a_i)$ in the
ambient probability space. Multilinearity and the vanishing
of mixed free cumulants \cite{NS} give
\[
\begin{aligned}
&\kappa_r^{h_{n,\tau}}
  \bigl(T_n(a_1),\ldots,T_n(a_r)\bigr)\\
&\quad=
\frac1{n^r}
\sum_{j_1,\ldots,j_r=1}^{n^2}
\kappa_r^{\omega_n}
\bigl(
\iota_{j_1}(a_1^\circ),\ldots,
\iota_{j_r}(a_r^\circ)
\bigr)\\
&\quad=
\frac1{n^r}\sum_{j=1}^{n^2}
\kappa_r^\tau(a_1^\circ,\ldots,a_r^\circ)\\
&\quad=
n^{2-r}\kappa_r^\tau(a_1,\ldots,a_r).
\end{aligned}
\]
Indeed, only terms with $j_1=\cdots=j_r$ survive. The last
equality uses the fact that cumulants of order at least two
vanish when one argument is scalar, so centering does not
change them. Finally, trace preservation of $E_n$ yields
\[
h_{n,\tau}(T_n(a))
=
n\bigl(\omega_n(E_n(a))-\tau(a)\bigr)
=0.
\]
Since $E_n$ preserves adjoints, $T_n(a^*)=T_n(a)^*$, so
\eqref{eq:cumgen}, applied to suitable adjoints, also covers joint
$*$-cumulants.
\end{proof}

\begin{remark}[Related results]\label{rem:weylrefs}
The arguments of this subsection are close to known ones, and we do not claim novelty for the individual steps.
\begin{enumerate}
\item In view of \eqref{eq:tensor}, Lemma~\ref{lem:avg} is the well-known fact that averaging over an orthonormal basis of unitaries of $M_n(\C)$ gives the normalized trace; see Werner \cite[Theorem 1]{Wer}, where the equivalence of the two properties is proved.
\item The proof of Proposition~\ref{prop:free} is a standard one. For a single centered unitary $u$ free from an algebra $B$, the freeness of $B$ and $u^*Bu$ is a lemma of Dykema and R\o rdam \cite[Lemma 1.2]{DR}, proved in the same way.
\item An asymptotic analogue of \eqref{eq:Tfree} appears in the work of Arizmendi, Nechita and Vargas on block-modified random matrices \cite[Section 7.6]{ANV}. Let $U_1,\ldots,U_{n^2}\in M_n(\C)$ be orthogonal unitaries, for instance the Weyl unitaries, let $\alpha_i\in\mathbb R$, and let $Y_d\in M_d(\C)\otimes M_n(\C)$ be self-adjoint, unitarily invariant random matrices converging in distribution to $\mu$. By \cite[Proposition 7.9]{ANV}, the matrices $\sum_i\alpha_i(1\otimes U_i)Y_d(1\otimes U_i)^*$ converge in distribution to the free convolution of the dilations of $\mu$ by the factors $\alpha_i$.
\item In the Brown case, \eqref{eq:cumgen} can also be obtained from the known formula for the cumulants of the blocks of a unitary with respect to free matrix units \cite[Proposition 1.12]{CU}, \cite[Theorem 14.18]{NS}: only the diagonal blocks enter, their mixed cumulants vanish, and summing over the $n$ blocks gives the factor $n^{2-r}$. For traces of powers it is also implicit in Baraquin's computation \cite[Lemma 3.2]{Bar}.
\end{enumerate}
What we use below is that \eqref{eq:Tfree} is an identity of operators in the reduced free product, valid simultaneously for all $a\in A$. We have not found it stated in this form in the literature.
\end{remark}

\section{Strong random matrix models and extension theory}\label{sec:matrix}

Throughout, a \emph{$*$-polynomial} is a noncommutative $*$-polynomial with complex coefficients. Let $(\mathcal C_k,\phi_k)$, $k\in\N\cup\{\infty\}$, be unital $C^*$-algebras with faithful states, and let $Y^{(k)}$ be tuples in $\mathcal C_k$, all of the same finite length. We say that $Y^{(k)}$ \emph{converges strongly} to $Y^{(\infty)}$ as $k\to\infty$ if, for every $*$-polynomial $P$,
\[
 \phi_k(P(Y^{(k)}))\longrightarrow \phi_\infty(P(Y^{(\infty)})),
 \qquad \norm{P(Y^{(k)})}\longrightarrow\norm{P(Y^{(\infty)})}.
\]
For an infinite countable family, strong convergence is understood on every finite subfamily. Tuples of $d\times d$ matrices are always considered in $(M_d(\C),\tr_d)$.

\vspace{0.2cm}
\noindent In this section we fix $n$ and let the sizes of the approximating matrices tend to infinity. For the random matrix models below, both limits hold almost surely.

\begin{theorem}[Strong block-Haar models]\label{thm:block}
 Fix $n\geq1$. For each $d\geq1$, let $V^{(d)}\in M_{nd}(\C)$ be Haar-distributed on the unitary group, and write it in $d\times d$ blocks as
 \[
 V^{(d)}=\sum_{i,j=1}^n e_{ij}\otimes V_{ij}^{(d)}.
 \]
 Then, almost surely, $(V_{ij}^{(d)})_{i,j=1}^n$ converges strongly to $(u_{ij}^{(n)})_{i,j=1}^n$ in $(\U^{nc}_{n,\red},h_n)$ as $d\to\infty$.
\end{theorem}
\begin{proof}
Inside $M_n(\C)\otimes M_d(\C)$ put $E_{ij}^{(d)}=e_{ij}\otimes I_d$. The deterministic family $(E_{ij}^{(d)})$ converges strongly to the matrix units $(e_{ij})$ in $(M_n(\C),\tr_n)$, since amplification changes neither norms nor normalized traces. The strong asymptotic freeness theorem of Collins and Male \cite[Theorem 1.4]{CM} gives, almost surely, strong convergence
\[
 \big((E_{ij}^{(d)})_{ij},V^{(d)}\big)
 \longrightarrow\big((e_{ij})_{ij},z\big)
 \quad\text{in } (\B_n(C(\T)),\omega_n).
\]
The limit $z$ is a Haar unitary free from the matrix units. For every $i,j$,
\[
 \sum_{k=1}^n E_{ki}^{(d)}V^{(d)}E_{jk}^{(d)}=I_n\otimes V_{ij}^{(d)}.
\]
Applying polynomial substitution to the preceding strong convergence shows that these simultaneous expressions converge strongly to $\sum_k e_{ki}ze_{jk}=u_{ij}^{(n)}$. Finally, for any $*$-polynomial $P$ in the block variables,
\begin{align*}
 \norm{I_n\otimes P((V_{ij}^{(d)}))}
 &=\norm{P((V_{ij}^{(d)}))},\\
 \tr_{nd}(I_n\otimes P((V_{ij}^{(d)})))
 &=\tr_d(P((V_{ij}^{(d)}))).
\end{align*}
The limit norm and trace in the ambient algebra restrict to the norm and trace $h_n$ on the relative commutant. This establishes the theorem.
\end{proof}

\begin{remark}\label{rem:sizes}
Convergence in $*$-distribution of this block model is due to C\'ebron and Ulrich \cite{CU}. The theorem of Collins and Male is stated for matrices of every size $N\geq1$, while we use it along the sizes $N=nd$, $d\to\infty$. Its proof applies along any sequence of sizes tending to infinity. Indeed, in \cite[Section 3]{CM} the Haar unitary is obtained from a GUE matrix by functional calculus, separately for each $N$, and the comparison uses only the almost sure convergence of empirical eigenvalue distributions, which passes to subsequences. The corresponding theorem for GUE matrices \cite[Theorem 1.6]{Male} combines estimates for each fixed $N$, with error probabilities that are summable in $N$ and hence along any subsequence, with a limiting argument for the deterministic matrices \cite[Appendix A]{Male} that is valid along any sequence. The same comment applies to Theorem~\ref{thm:generalMF}. 
\end{remark}

\vspace{0.2cm}
\noindent The strongly convergent matrix models above allow us to explicitly prove that $\U^{nc}_{n,\red}$ is MF. For the sake of exposition, we spell out the following construction:
\begin{corollary}[MF property]\label{cor:MF}
 For every $n\geq1$, $\U^{nc}_{n,\red}$ embeds unitally into
 \[
 \prod_{d\geq1}M_d(\C)\ \big/\ \bigoplus_{d\geq1}M_d(\C),
 \]
 where the product is the bounded product and the direct sum is the ideal of norm-null sequences. In particular, $\U^{nc}_{n,\red}$ is an MF algebra.
\end{corollary}

\begin{proof}
Write $\mathcal A=\U^{nc}_{n,\red}$ and $u=(u_{ij}^{(n)})_{1\leq i,j\leq n}$. By Theorem~\ref{thm:block}, the block tuples $(V_{ij}^{(d)})_{i,j}$ almost surely converge strongly to $u$. We fix one outcome for which this holds, and denote the resulting deterministic tuples by
\[
Y^{(d)}=\bigl(Y_{ij}^{(d)}\bigr)_{1\leq i,j\leq n}\in M_d(\C)^{n^2},\qquad d\geq1.
\]
Then, for every $*$-polynomial $P$ in $n^2$ variables,
\begin{equation}\label{eq:MF-deterministic}
\lim_{d\to\infty}\norm{P(Y^{(d)})}=\norm{P(u)}.
\end{equation}
Let $\mathcal M=\prod_{d\geq1}M_d(\C)$ and $\mathcal J=\bigoplus_{d\geq1}M_d(\C)$, and let $q:\mathcal M\to \mathcal M/\mathcal J$ be the quotient map. We use the quotient-norm formula
\begin{equation}\label{eq:MF-quotient-norm}
\norm{q((a_d)_{d\geq1})}=\limsup_{d\to\infty}\norm{a_d},\qquad (a_d)_{d\geq1}\in\mathcal M.
\end{equation}
The set $\mathcal A_0=\{P(u)\}$, where $P$ runs through all $*$-polynomials, is a norm-dense unital $*$-subalgebra of $\mathcal A$. By \eqref{eq:MF-deterministic}, the sequence $(P(Y^{(d)}))_{d\geq1}$ is norm bounded for every $P$. We therefore define
\[
\Psi_0:\mathcal A_0\longrightarrow \mathcal M/\mathcal J,\qquad
\Psi_0(P(u))=q\bigl((P(Y^{(d)}))_{d\geq1}\bigr).
\]
This is independent of the polynomial representative: if $P(u)=R(u)$, then \eqref{eq:MF-deterministic}, applied to $P-R$, gives
\[
\norm{P(Y^{(d)})-R(Y^{(d)})}=\norm{(P-R)(Y^{(d)})}\longrightarrow\norm{(P-R)(u)}=0,
\]
so the two sequences differ by an element of $\mathcal J$. Polynomial evaluation and the quotient map are unital $*$-homomorphisms, and hence so is $\Psi_0$. Moreover, \eqref{eq:MF-deterministic} and \eqref{eq:MF-quotient-norm} imply
\[
\norm{\Psi_0(P(u))}=\limsup_{d\to\infty}\norm{P(Y^{(d)})}=\norm{P(u)}.
\]
Thus $\Psi_0$ is isometric, and it extends by continuity to an isometric unital $*$-homomorphism $\Psi:\mathcal A\to \mathcal M/\mathcal J$. This is the required embedding. Since $\mathcal A$ is separable, it is MF.
\end{proof}

\begin{remark}
Corollary~\ref{cor:MF} can also be deduced from \cite[Theorem 3.3.3]{HLSW}: since $M_n(\C)$ and $C(\T)$ are separable AH algebras with faithful tracial states, $M_n(\C)\rdstar C(\T)$ is MF, and the MF property passes to $C^*$-subalgebras. It is likewise a case of \cite[Corollary 7.3]{Rob}. The block-Haar proof supplies, in addition, a concrete norm-convergent model for the defining unitary matrix. For each $d$ and each outcome, the matrix $V^{(d)}$ is unitary, so $u_{ij}\mapsto V_{ij}^{(d)}$ defines a representation $\rho_d:\U_n^{nc}\to M_d(\C)$ of the \emph{universal} algebra; the maps $\rho_d$ are not asserted to factor through the reduced algebra.
\end{remark}

\subsection{The general matrix approximation theorem}

The preceding argument has a version for arbitrary tracial sources with strong matrix models. We give the hypothesis explicitly, so that no implication from Connes embeddability or from the abstract MF property alone is needed.

\begin{definition}
 A separable unital $C^*$-algebra $A$ with faithful trace $\tau$ admits a strong tracial matrix model if some countable generating family $(a_s)_{s\geq1}$ has deterministic approximations $a_s^{(d)}\in M_{k_d}(\C)$, $k_d\to\infty$, converging strongly to $(a_s)_{s\geq1}$ in $(A,\tau)$.
\end{definition}

\begin{theorem}[Matrix models for general sources]\label{thm:generalMF}
 Suppose $(A,\tau)$ admits a strong tracial matrix model. Then for every $n\geq1$ the ambient reduced free product $\B_n(A)$ admits a strong tracial matrix model and is MF. Consequently the reduced quantum homomorphism algebra $\U_{\tau,n}(A)$ is MF.
\end{theorem}
\begin{proof}
Fix $n$ and use the deterministic tuples from the definition, passing to a subsequence if necessary so that $k_d$ is strictly increasing. In $M_{nk_d}(\C)$ put
\[
 E_{ij}^{(d)}=e_{ij}\otimes I_{k_d},\qquad
 D_s^{(d)}=I_n\otimes a_s^{(d)}.
\]
These families together converge strongly to $e_{ij}\otimes1$ and $1\otimes a_s$ in $(M_n(\C)\otimes A,\tr_n\otimes\tau)$. To justify amplified norm convergence, the initial strong model induces an injective $*$-homomorphism
\[
 A\hookrightarrow \prod_{d\geq1}M_{k_d}(\C)\big/\bigoplus_{d\geq1}M_{k_d}(\C),
 \qquad a_s\mapsto[(a_s^{(d)})_d],
\]
by polynomial evaluation, equality of quotient norms with limit norms, and extension by continuity. Tensoring with $M_n(\C)$ preserves injectivity, and the matrix amplification of the quotient identifies canonically with the quotient of the amplified products. Thus every $*$-polynomial $Q$ with matrix coefficients in finitely many $a_s$ has
\[
 \limsup_d\norm{Q((a_s^{(d)}))}=\norm{Q((a_s))}.
\]
The same reasoning applies on any subsequence of the strong model, proving norm convergence. Joint normalized trace convergence follows entrywise.

\vspace{0.2cm}
\noindent Let $V^{(d)}$ be Haar unitary in $M_{nk_d}(\C)$. By the theorem of Collins and Male \cite[Theorem 1.4]{CM}, the deterministic family together with $V^{(d)}$ almost surely converges strongly, along this sequence of dimensions, to $M_n(\C)\otimes A$ and a free Haar unitary $v$ in
\[
 \big(M_n(\C)\otimes A,\tr_n\otimes\tau\big)\rdstar(C(\T),h_{\T}).
\]
In this limit space, $M_n(\C)\otimes1$ and $v(1\otimes A)v^*$ are free. Indeed, a centered alternating word in the two algebras, after replacing the second algebra by conjugates, expands as an alternating product of centered elements of $M_n(\C)\otimes A$ and the letters $v,v^*$, both of which have trace zero. Thus its trace vanishes. Both subalgebras have their original traces, so their generated subalgebra is canonically the reduced free product $\B_n(A)$ by faithfulness.

\vspace{0.2cm}
\noindent It follows by substitution that $(E_{ij}^{(d)}, V^{(d)}D_s^{(d)}(V^{(d)})^*)$ is a strongly convergent model for the generating family of $\B_n(A)$. Taking one sample path as above, polynomial evaluation defines an isometric map into the matrix product quotient and extends to a unital $*$-embedding. Hence $\B_n(A)$ is MF. The MF property passes to its separable unital $C^*$-subalgebra $\U_{\tau,n}(A)$ by restriction.
\end{proof}

\vspace{0.2cm}
\noindent
As in the Brown case, the proof gives an explicit model for the generators of $\U_{\tau,n}(A)$ itself.

\begin{corollary}[Block models]\label{cor:blocks}
 Let $(a_s)_{s\geq1}$ and $(a_s^{(d)})_{s\geq1}\subset M_{k_d}(\C)$ be as in the definition of a strong tracial matrix model, with $k_d$ strictly increasing. Let $V^{(d)}\in M_{nk_d}(\C)$ be Haar unitary, put
 \[
 Z_s^{(d)}=V^{(d)}\big(I_n\otimes a_s^{(d)}\big)(V^{(d)})^*
 =\sum_{i,j=1}^n e_{ij}\otimes Z_{s,ij}^{(d)},
 \]
 and let $a_{s,ij}=\sum_k e_{ki}a_se_{jk}$ be the coefficients of $a_s$. Then, almost surely, $(Z_{s,ij}^{(d)})_{s,i,j}$ converges strongly to the generating family $(a_{s,ij})_{s,i,j}$ of $(\U_{\tau,n}(A),h_{n,\tau})$. The same holds if the $a_s^{(d)}$ are random, independent of $V^{(d)}$, and almost surely converge strongly to $(a_s)_{s\geq1}$.
\end{corollary}
\begin{proof}
By the proof of Theorem~\ref{thm:generalMF}, almost surely $(E_{ij}^{(d)},Z_s^{(d)})$ converges strongly to $(e_{ij},a_s)$ in $\B_n(A)$. Since $\sum_kE_{ki}^{(d)}Z_s^{(d)}E_{jk}^{(d)}=I_n\otimes Z_{s,ij}^{(d)}$, the claim follows by polynomial substitution, exactly as at the end of the proof of Theorem~\ref{thm:block}. The $a_{s,ij}$ generate $\U_{\tau,n}(A)$ by the remark after \eqref{eq:coeff}. In the random case, condition on $(a_s^{(d)})_{s,d}$ and use Fubini's theorem.
\end{proof}

\begin{remark}
For $A=C(\T)$ one may take $a^{(d)}=U_d$, a Haar unitary in $M_d(\C)$ independent of $V^{(d)}$. The resulting model $V^{(d)}(I_n\otimes U_d)(V^{(d)})^*$ is not a Haar unitary in $M_{nd}(\C)$ if $n\geq2$, but its blocks and those in Theorem~\ref{thm:block} converge strongly to the same limit.
\end{remark}

\begin{remark}\label{rem:robert}
The MF statement of Theorem~\ref{thm:generalMF} can also be deduced from known results. If $A$ is AH, it follows from \cite[Theorem 3.3.3]{HLSW}, as above. In general, a strong tracial matrix model provides a trace-preserving embedding of $(A,\tau)$ into an ultrapower of the universal UHF algebra $M_{\mathbb Q}$. Since $M_{\mathbb Q}$ is selfless, \cite[Theorem 7.1]{Rob} shows that $\B_n(A)=(M_n(\C),\tr_n)\rdstar(A,\tau)$ embeds in such an ultrapower as well. What the present proof adds is the explicit model of Corollary~\ref{cor:blocks}.
\end{remark}

\subsection{Extension semigroups}

A separable $C^*$-algebra $B$ is \emph{quasidiagonal} if there are completely positive contractive maps $\varphi_k:B\to M_{d_k}(\C)$ such that $\norm{\varphi_k(xy)-\varphi_k(x)\varphi_k(y)}\to0$ and $\norm{\varphi_k(x)}\to\norm x$ for all $x,y\in B$; if $B$ is unital, the maps may be taken unital. A tracial state $\tau$ on a unital $C^*$-algebra $B\subset\mathcal B(H)$ is \emph{amenable} if it extends to a state $\varphi$ on $\mathcal B(H)$ with $\varphi(uTu^*)=\varphi(T)$ for every unitary $u\in B$ and every $T\in\mathcal B(H)$. See \cite{BO}.

\vspace{0.2cm}
\noindent We recall three standard facts. First, every unital quasidiagonal $C^*$-algebra has an amenable trace. An amenable trace can be characterized by unital completely positive (UCP) maps into matrices, asymptotically multiplicative in the normalized Hilbert--Schmidt norm and converging to the trace after normalization. In the quasidiagonal case asymptotically multiplicative, asymptotically isometric UCP maps exist, and a weak$^*$ cluster point of their normalized traces is amenable (passing to a convergent subnet or subsequence). Second, exactness implies local reflexivity, and for a locally reflexive $C^*$-algebra an amenable trace yields an injective tracial GNS von Neumann algebra (\cite[Corollary 9.4.1]{BO} for the first statement, \cite[Corollaries 4.3.4 and 4.3.6]{BrownIM} for the second). Third, a separable unital MF algebra with an extension semigroup that is a group must be quasidiagonal \cite[Corollary 13.5 in the arXiv version]{BrownQD}.

\vspace{0.2cm}
\noindent We call a tracial state $\tau$ on $A$ \emph{diffuse} if the GNS von Neumann algebra $\pi_\tau(A)''$ is diffuse; this agrees with the definition used in \cite[Section 3.2]{FMP}.

\begin{theorem}[Extension semigroups]\label{thm:ext}
 Let $(A,\tau)$ be a separable unital exact $C^*$-algebra with a faithful diffuse tracial state and a strong tracial matrix model. For $n\geq2$,
 \[
 \U_{\tau,n}(A)\text{ is MF but not quasidiagonal},\quad
 \Ext(\U_{\tau,n}(A))\text{ is not a group}.
 \]
\end{theorem}
\begin{proof}
Theorem~\ref{thm:generalMF} gives the MF property. By \cite[Theorem 3.3(2),(4)]{FMP}, the algebra $\U_{\tau,n}(A)$ is exact and simple, and $h_{n,\tau}$ is its unique tracial state. By \cite[Theorem 3.6(1)]{FMP}, applied to the diffuse source trace and $n\geq2$, the von Neumann algebra generated by this reduced algebra in the GNS representation of its trace is a nonamenable factor, of type $\mathrm{II}_1$ since $h_{n,\tau}$ is a trace; in particular, it is not injective \cite{Con}.

\vspace{0.2cm}
\noindent If the reduced algebra were quasidiagonal, it would have an amenable trace, which must be $h_{n,\tau}$ by uniqueness. Exactness and the amenable trace criterion would force the GNS von Neumann algebra to be injective, a contradiction. Therefore the reduced algebra is not quasidiagonal. Since it is separable, unital and MF, the implication recalled above from extension theory shows that its extension semigroup cannot be a group.
\end{proof}

\begin{corollary}[The Brown case]\label{cor:BrownExt}
 For every $n\geq2$, the reduced Brown algebra $\U^{nc}_{n,\red}$ is MF but not quasidiagonal, and
 \[
 \Ext(\U^{nc}_{n,\red})\text{ is not a group}.
 \]
 For $n=1$, $\U^{nc}_{1,\red}=C(\T)$ is nuclear, so its extension semigroup is a group.
\end{corollary}
\begin{proof}
Apply Theorem~\ref{thm:ext} with $A=C(\T)$ and Haar measure; this source is nuclear and exact, its trace is faithful and diffuse, and the diagonal matrices of roots of unity form a strong tracial model for the coordinate unitary. Equivalently, in the Brown case, MF follows from the explicit block-Haar model of Theorem~\ref{thm:block}. For $n=1$ use \cite{CE}.
\end{proof}

\begin{remark}\label{rem:LF}
In the Brown case the von Neumann algebra generated by $\U^{nc}_{n,\red}$ in the GNS representation of $h_n$ is known explicitly: Dykema \cite[Theorem 3.4 in the arXiv version]{DykM} proved that $L(\mathbb Z)*M_n(\C)\cong L(\F_{n^2})\otimes M_n(\C)$, and in combination with \eqref{eq:tensor} this shows that it is isomorphic to the free group factor $L(\F_{n^2})$.
\end{remark}

\begin{corollary}[Commutative sources]\label{cor:commutative}
 Let $X$ be a compact metrizable space with a nonatomic Borel probability measure $\mu$ of full support. Then for every $n\geq2$,
 \[
 \Ext(\U_{n,\mu}(C(X)))\text{ is not a group}.
 \]
\end{corollary}
\begin{proof}
The algebra $C(X)$ is separable and nuclear. Its integration trace is faithful by full support and diffuse by nonatomicity. It admits a deterministic strong tracial matrix model: take points $(x_j)_{j\geq1}$ in $X$ with empirical measures converging weakly to $\mu$ and put $D_d(f)=\operatorname{diag}(f(x_1),\ldots,f(x_d))$. Such a sequence exists, for example by fixing a sample path of independent $\mu$-distributed points on which the law of large numbers holds simultaneously for a countable dense subset of $C(X)$. Full support and weak convergence imply that the sample points eventually meet every fixed nonempty open set. Thus $\norm{D_d(f)}\to\norm f_\infty$ for every $f\in C(X)$, and normalized traces converge to integration. As $D_d$ is a $*$-homomorphism, the same holds for joint $*$-polynomials. Theorem~\ref{thm:ext} applies.
\end{proof}

\begin{example}\label{ex:gen}
Theorems~\ref{thm:generalMF} and \ref{thm:ext} and Corollary~\ref{cor:blocks} apply in the following cases.
\begin{enumerate}
\item $A=C(K)$ with $K\subset\mathbb R^k$ compact and a nonatomic measure of full support, by Corollary~\ref{cor:commutative}. For $K=[-2,2]$ one obtains a reduced version of the universal $C^*$-algebra generated by the entries of a self-adjoint $n\times n$ matrix with spectrum in $[-2,2]$; for $K=\T$ and Haar measure one recovers $\U^{nc}_{n,\red}$.
\item $A=C_r^*(\F_k)$, $k\geq1$, with its canonical trace. A strong model is given by independent Haar unitaries, by \cite{CM}; see also \cite{HT}. This algebra is exact and its trace is diffuse.
\item Reduced free products of finitely many algebras with strong tracial matrix models, with respect to their traces. By \cite[Theorem 7.1]{Rob} such a free product again embeds trace-preservingly in an ultrapower of the universal UHF algebra $M_{\mathbb Q}$, and hence has a strong tracial matrix model; compare also Pisier's theorem on strong convergence for reduced free products \cite{Pis}. Exactness is preserved by \cite{DykEx}. (For Theorem~\ref{thm:ext} the free product trace must also be diffuse, for instance because one of the factors has a diffuse trace.)
\end{enumerate}
\end{example}

\begin{remark}\label{rem:multi}
Let $B=\bigoplus_iM_{n_i}(\C)$ be a finite-dimensional $C^*$-algebra with a faithful tracial state $\mu$. By \cite[Section 3.1.3]{FMP}, the reduced algebra $\U_{\tau,\mu}(A,B)$ is the reduced free product of the one-block algebras $\U_{n_i,\tau}(A)$ with respect to the traces $h_{n_i,\tau}$. If $(A,\tau)$ has a strong tracial matrix model, then so does each block, by Corollary~\ref{cor:blocks}, and $\U_{\tau,\mu}(A,B)$ is MF as in Example~\ref{ex:gen}(iii). If moreover $A$ is exact, $\tau$ is diffuse and $\sum_in_i\geq2$, then $\U_{\tau,\mu}(A,B)$ is exact with unique trace \cite[Theorem A]{FMP}, and its von Neumann algebra is a nonamenable factor \cite[Theorem 3.8(1)]{FMP}. The proof of Theorem~\ref{thm:ext} then shows that $\Ext(\U_{\tau,\mu}(A,B))$ is not a group.
\end{remark}

\section{Rapid decay and strong circular convergence}\label{sec:circular}

In this section $A=C(\T)$, $\tau=h_{\T}$, and we use the notation of \eqref{eq:brown}. Let $\chi:M_n(\U^{nc}_{n,\red})\to\U^{nc}_{n,\red}$ be the unnormalized matrix trace,
\[
 \chi([b_{ij}])=\sum_{i=1}^n b_{ii},
 \qquad X_{n,p}=\chi((u^{(n)})^p)\quad(p\geq1).
\]
In the following, the operator norm refers to the reduced algebra, not to the universal $C^*$-norm on $\U_n^{nc}$. This distinction is essential for strong convergence.

\begin{corollary}[Free Haar representation]\label{cor:haar}
 Put $v_j=W_jzW_j^*$ for $1\leq j\leq n^2$. The unitaries $(v_j)_{j=1}^{n^2}$ are freely independent Haar unitaries with respect to $\omega_n$ and
 \begin{equation}\label{eq:Xsum}
 X_{n,p}=T_n(z^p)=nE_n(z^p)=\frac1n\sum_{j=1}^{n^2}v_j^p
 \qquad(p\geq1).
 \end{equation}
 For any $r\geq1$, $p_1,\ldots,p_r\geq1$ and $\varepsilon_i\in\{1,*\}$, if $v$ is a Haar unitary, then
 \begin{equation}\label{eq:Xcumul}
 \kappa_r^{h_n}(X_{n,p_1}^{\varepsilon_1},\ldots,X_{n,p_r}^{\varepsilon_r})
 = n^{2-r}\kappa_r\big((v^{p_1})^{\varepsilon_1},\ldots,
       (v^{p_r})^{\varepsilon_r}\big).
 \end{equation}
\end{corollary}
\begin{proof}
The unitary $z$ corresponds to $u^{(n)}$ under \eqref{eq:tensor}, so $z^p$ corresponds to $(u^{(n)})^p$. Formula \eqref{eq:E} now gives $nE_n(z^p)=X_{n,p}$. Since $h_{\T}(z^p)=0$, this is also $T_n(z^p)$, and \eqref{eq:Xsum} follows from Theorem~\ref{thm:weyl}. The conjugate copies of $C(\T)$ are free by Proposition~\ref{prop:free}, and each conjugated unitary is Haar by trace preservation. Applying \eqref{eq:cumgen} proves \eqref{eq:Xcumul} for $r\geq2$; both sides vanish for $r=1$.
\end{proof}

\begin{remark}
The \emph{same} Haar unitaries $v_j$ are used for every $p$. For finite $n$ the elements $X_{n,p}$, $p\geq1$, are therefore not free from each other: for instance, \eqref{eq:Xcumul} gives $\kappa_3^{h_n}(X_{n,1},X_{n,1},X_{n,2}^*)=n^{-1}\kappa_3(v,v,v^{-2})=n^{-1}\neq0$.
\end{remark}

\begin{lemma}[Baraquin's moment limit]\label{lem:moments}
 The family $(X_{n,p})_{p\geq1}$ converges jointly in $*$-distribution to a free family $(c_p)_{p\geq1}$ of standard circular elements. Here $c$ is standard circular if $\kappa_2(c,c^*)=\kappa_2(c^*,c)=1$ and all its other $*$-cumulants vanish.
\end{lemma}
\begin{proof}
For a Haar unitary $v$ and nonzero integer $q$, $\tau(v^q)=0$. Therefore
\begin{align*}
 \kappa_1(v^p)&=0, &
 \kappa_2(v^p,v^q)&=0, &
 \kappa_2(v^p,(v^q)^*)&=\delta_{pq},\\
 \kappa_2((v^p)^*,(v^q)^*)&=0, &
 \kappa_2((v^p)^*,v^q)&=\delta_{pq}.
\end{align*}
By \eqref{eq:Xcumul}, the cumulants of order two of the $X_{n,p}$ agree with these values for every $n$. For fixed arguments, every cumulant of order $r\geq3$ tends to zero because $n^{2-r}\to0$. The limiting joint cumulants are precisely those of a free family of standard circular elements. Since each joint moment is a finite sum of products of cumulants over noncrossing partitions, all joint $*$-moments converge. This recovers \cite[Theorem 3.1]{Bar}.
\end{proof}

\subsection{Uniform rapid decay and Miyagawa's criterion}

For a $*$-polynomial $P$ in $m$ variables, define its weighted degree $L(P)$ by assigning weight $p$ to each occurrence of the variable $x_p$ or $x_p^*$ and taking the maximum over its nonzero monomials. Constants have weight zero. Thus $L(P)\leq m\deg P$.

\begin{proposition}[Uniform rapid decay]\label{prop:rd}
 For every $m,n\geq1$ and every $*$-polynomial $P$ in $m$ variables,
 \begin{equation}\label{eq:RD}
 \begin{split}
 \norm{P(X_{n,1},\ldots,X_{n,m})}
 &\leq \left(\sum_{\ell=0}^{L(P)}(\ell+1)^2\right)^{1/2}
        \norm{P(X_{n,1},\ldots,X_{n,m})}_{2,h_n}\\
 &\leq m^{3/2}(\deg P+1)^{3/2}
        \norm{P(X_{n,1},\ldots,X_{n,m})}_{2,h_n}.
 \end{split}
 \end{equation}
 Here $\norm{x}_{2,h_n}=h_n(x^*x)^{1/2}$, and the constants are independent of $n$.
\end{proposition}
\begin{proof}
Write $N=n^2$. The subalgebra $C^*(v_1,\ldots,v_N)\subset\B_n(C(\T))$ is canonically isomorphic to $C_r^*(\F_N)$ by $\lambda(g_j)\mapsto v_j$, where $g_j$ are the free generators. Indeed, the trace of a nonempty reduced group word is zero: group together consecutive letters from the same generator to obtain an alternating product of centered nonzero powers of the $v_j$. Thus the trace on the group algebra is the canonical group trace, and its GNS representation is the regular one. Faithfulness of $\omega_n$ on the ambient algebra ensures that this is the actual $C^*$-norm of the generated subalgebra.

\vspace{0.2cm}
\noindent In this subalgebra, \eqref{eq:Xsum} expresses each $X_{n,p}$ as a sum of words of length $p$. Set $Q=P(X_{n,1},\ldots,X_{n,m})$. Expanding $P$ and reducing group words shows that $Q$ is supported on words of length at most $L=L(P)$. Decompose $Q=\sum_{\ell=0}^{L}Q_\ell$, with each $Q_\ell$ supported on words of length exactly $\ell$. Haagerup's inequality \cite{Haa} gives
\[
 \norm{Q_\ell}\leq (\ell+1)\norm{Q_\ell}_{2,\omega_n},
\]
uniformly in the number of free generators. Since the homogeneous word spaces are pairwise orthogonal in $L^2(\omega_n)$, the triangle inequality and Cauchy--Schwarz yield
\begin{align*}
 \norm{Q}
 &\leq\sum_{\ell=0}^{L}(\ell+1)\norm{Q_\ell}_{2,\omega_n}\\
 &\leq\left(\sum_{\ell=0}^{L}(\ell+1)^2\right)^{1/2}
       \left(\sum_{\ell=0}^{L}\norm{Q_\ell}_{2,\omega_n}^2\right)^{1/2}\\
 &\leq (L+1)^{3/2}\norm{Q}_{2,\omega_n}.
\end{align*}
Because $Q$ belongs to the commutant, $\omega_n(Q^*Q)=h_n(Q^*Q)$. Finally, $L+1\leq m(\deg P+1)$. This proves both inequalities.
\end{proof}

\begin{proposition}[Miyagawa {\cite[Proposition 3.4]{Miy}}]\label{prop:miy}
 Let $(\mathcal C_n,\phi_n)$, $n\in\N\cup\{\infty\}$, be unital $C^*$-algebras with faithful states, and let $Y^{(n)}=(Y^{(n)}_1,\ldots,Y^{(n)}_m)$ be tuples in $\mathcal C_n$. Suppose that for every $*$-polynomial $P$,
 \[
 \phi_n(P(Y^{(n)}))\longrightarrow\phi_\infty(P(Y^{(\infty)})),
 \]
 and that there exist constants $C,D>0$, independent of $n$ and $P$, such that
 \[
 \norm{P(Y^{(n)})}\leq C(\deg P+1)^D
       \norm{P(Y^{(n)})}_{2,\phi_n},\qquad n\in\N.
 \]
 Then $Y^{(n)}$ converges strongly to $Y^{(\infty)}$. Moreover, for every self-adjoint $*$-polynomial $P$ the spectra of $P(Y^{(n)})$ converge to the spectrum of $P(Y^{(\infty)})$ in Hausdorff distance.
\end{proposition}

\begin{theorem}[Strong circular convergence]\label{thm:strongcirc}
 Let $(c_p)_{p\geq1}$ be a free family of standard circular elements in a tracial $C^*$-probability space with faithful trace $\tau_\infty$. Then, for every $m\geq1$ and every $*$-polynomial $P$ in $m$ variables,
 \begin{equation}\label{eq:strongcirc}
 \lim_{n\to\infty}\norm{P(X_{n,1},\ldots,X_{n,m})}
 =\norm{P(c_1,\ldots,c_m)}.
 \end{equation}
 Together with Lemma~\ref{lem:moments}, this says that $(X_{n,p})_{p\geq1}$ converges strongly to $(c_p)_{p\geq1}$. For every self-adjoint $P$ one also has
 \[
 \lim_{n\to\infty}
 d_H\big(\sigma(P(X_{n,1},\ldots,X_{n,m})),
          \sigma(P(c_1,\ldots,c_m))\big)=0.
 \]
\end{theorem}
\begin{proof}
Fix $m$. The states $h_n$ on the reduced algebras and $\tau_\infty$ on the limit algebra are faithful. Lemma~\ref{lem:moments} establishes joint moment convergence, while Proposition~\ref{prop:rd} verifies uniform rapid decay with $C=m^{3/2}$ and $D=3/2$. Proposition~\ref{prop:miy} applies and yields both conclusions. Since $m$ was arbitrary, strong convergence holds for the entire family.
\end{proof}

\begin{remark}
The rapid decay estimate concerns the given polynomial filtration on the subalgebra generated by the traces of powers. We do not need, or assert, a global rapid decay estimate for the Brown algebra relative to its original $n^2$ generators. For comparison, the full universal norm satisfies $\norm{\chi(u^p)}_{\mathrm{univ}}=n$: the upper bound follows by the triangle inequality on diagonal entries of a unitary, and equality follows from the character $u\mapsto I_n$. Thus the result is specific to the reduced norms.
\end{remark}

\subsection{Exact finite-size norms}

The averaging construction also determines the norm of each trace of a power at finite $n$. The next lemma is a special case of the Akemann--Ostrand formula \cite{AO}; we include a short proof.

\begin{lemma}[Sums of free Haar unitaries]\label{lem:sumhaar}
 If $w_1,\ldots,w_N$ are freely independent Haar unitaries in a $C^*$-probability space with faithful trace and $N\geq2$, then
 \[
 \norm{w_1+\cdots+w_N}=2\sqrt{N-1}.
 \]
\end{lemma}
\begin{proof}
As above, $C^*(w_1,\ldots,w_N)$ is canonically $C_r^*(\F_N)$. Let $B=\sum_{j=1}^N\lambda(g_j)$ and consider the self-adjoint operator
\[
 H=\begin{pmatrix}0&B\\ B^*&0\end{pmatrix}
 \quad\text{on}\quad \ell^2(\F_N)\oplus\ell^2(\F_N).
\]
Then $\norm{H}=\norm{B}$. View $H$ as the adjacency operator of the bipartite graph consisting of two copies of $\F_N$, with an edge joining the right vertex $h$ to the left vertex $g_jh$ for each $j$. Every vertex has exactly $N$ neighbors. A nonbacktracking closed path would give a nonempty alternating product of generators and inverse generators equal to the identity. Consecutive edge labels on a nonbacktracking path are distinct, so the product has no cancellations; this is impossible in a free group. Each connected component is therefore an infinite $N$-regular tree (a bi-infinite line if $N=2$).

\vspace{0.2cm}
\noindent For completeness, the adjacency operator of such a tree has norm $2\sqrt{N-1}$. Orient edges toward a fixed infinite end, so every vertex has one parent and $N-1$ children. If $Jf(x)=f(\operatorname{parent}(x))$, then $\norm{Jf}^2=(N-1)\norm{f}^2$ and the adjacency operator is $J+J^*$; its norm is at most $2\sqrt{N-1}$. Conversely, choose a root $o$ and, for $R\geq1$, take
\[
 f_R(x)=(N-1)^{-d(o,x)/2}\,\mathbf1_{\{d(o,x)\leq R\}}.
\]
There are $N(N-1)^{k-1}$ vertices at distance $k\geq1$ from $o$. Thus
\[
 \norm{f_R}^2=1+\frac{RN}{N-1},\qquad
 \langle f_R,H f_R\rangle=\frac{2RN}{\sqrt{N-1}}.
\]
The Rayleigh quotient tends to $2\sqrt{N-1}$. This proves the claimed norm on each component and hence the same norm for $H$.
\end{proof}

\begin{corollary}[Exact norm]\label{cor:exact}
 For every $p\geq1$,
 \[
 \norm{X_{n,p}}=
 \begin{cases}
  1,&n=1,\\
  2\sqrt{1-n^{-2}},&n\geq2.
 \end{cases}
 \]
 In particular, $\norm{X_{n,p}}\to2=\norm{c_p}$ as $n\to\infty$.
\end{corollary}
\begin{proof}
For fixed $p\geq1$, the powers $v_j^p$ are again freely independent Haar unitaries: their nonzero integral powers have zero trace, and they belong to the original free subalgebras. Thus, if $n\geq2$, Lemma~\ref{lem:sumhaar} applied to $N=n^2$ gives
\[
 \norm{X_{n,p}}=n^{-1}\norm{\textstyle\sum_{j=1}^{n^2}v_j^p}
 =\frac{2\sqrt{n^2-1}}{n}.
\]
If $n=1$, then $X_{1,p}=z^p$ is a unitary.
\end{proof}

\section{Rates of convergence}\label{sec:rates}

We now ask how fast the norms in Theorem~\ref{thm:strongcirc} converge; see the introduction and \cite{CGV2} for why such quantitative information is useful. The idea is simple. By rapid decay, the norm of an element is determined by a single high moment, up to a small error, and high moments of polynomials in the $X_{n,p}$ can be compared with those of the limit by means of \eqref{eq:Xcumul}. We make no attempt to optimize the resulting rate.

\vspace{0.2cm}
\noindent Fix $m\geq1$ and write $X_n=(X_{n,1},\ldots,X_{n,m})$ and $c=(c_1,\ldots,c_m)$. For a $*$-polynomial $P$ in $m$ variables, let $\norm{P}_{\mathrm{coef}}$ be the sum of the absolute values of its coefficients.

\begin{lemma}[Comparison of moments]\label{lem:compare}
 Let $Q$ be a $*$-polynomial in $m$ variables of degree at most $L$. Then, for every $n\geq1$,
 \[
 \big|h_n(Q(X_n))-\tau_\infty(Q(c))\big|\leq\frac{64^L}{n}\,\norm{Q}_{\mathrm{coef}} .
 \]
\end{lemma}
\begin{proof}
By linearity we may assume that $Q$ is a monomial. Constants contribute nothing, and the bound increases with $L$, so we may also assume that $Q$ has length exactly $L\geq1$, say with letters $x_{p_1}^{\varepsilon_1},\ldots,x_{p_L}^{\varepsilon_L}$. Let $v$ be a Haar unitary and put $w_i=(v^{p_i})^{\varepsilon_i}$. By the moment-cumulant formula and \eqref{eq:Xcumul},
\[
 h_n(Q(X_n))=\sum_{\pi\in NC(L)}\ \prod_{B\in\pi}n^{2-|B|}\,\kappa_{|B|}\big((w_i)_{i\in B}\big).
\]
Partitions with a singleton contribute zero. Pair partitions contribute exactly $\tau_\infty(Q(c))$, by the second-order cumulants computed in the proof of Lemma~\ref{lem:moments}. In every remaining partition all blocks have size at least two and some block has size at least three, so the power of $n$ is at most $n^{-1}$.

\vspace{0.2cm}
\noindent It remains to bound the cumulants. A cumulant $\kappa_r$ of unitaries is a sum over $NC(r)$ of products of moments, each of modulus at most one, weighted by values of the M\"obius function of $NC(r)$. There are at most $4^r$ terms, and these values have modulus at most $4^r$, being products of Catalan numbers \cite{NS}. Hence $|\kappa_r|\leq16^r$, each partition contributes at most $16^L/n$, and there are at most $4^L$ partitions.
\end{proof}

\begin{proposition}[A logarithmic rate]\label{prop:rate}
 Let $P$ be a $*$-polynomial in $m$ variables with $P(c)\neq0$. There is a constant $C_P<\infty$ such that, for all $n\geq3$,
 \[
 \Big|\,\norm{P(X_n)}-\norm{P(c)}\,\Big|\leq C_P\,\frac{\log\log n}{\log n}.
 \]
\end{proposition}
\begin{proof}
Let $q=\deg P$. We may assume that $q\geq1$, and it suffices to treat large $n$. Put $b_n=P(X_n)^*P(X_n)$, $b=P(c)^*P(c)$ and $\beta=\norm b>0$.

\vspace{0.2cm}
\noindent \emph{Step 1: norms and moments.} Let $k\geq1$ and $\rho_k=m^3(2kq+1)^3$. Proposition~\ref{prop:rd}, applied to the polynomial $(P^*P)^k$ of degree at most $2kq$, gives $\norm{b_n}^{2k}=\norm{b_n^k}^2\leq\rho_k\,h_n(b_n^{2k})$. Since also $h_n(b_n^{2k})\leq\norm{b_n}^{2k}$, we have
\begin{equation}\label{eq:sandwich}
 h_n(b_n^{2k})\leq\norm{b_n}^{2k}\leq\rho_k\,h_n(b_n^{2k}),
 \qquad
 \tau_\infty(b^{2k})\leq\beta^{2k}\leq\rho_k\,\tau_\infty(b^{2k}).
\end{equation}
The second chain follows from the first by letting $n\to\infty$ and using Theorem~\ref{thm:strongcirc}.

\vspace{0.2cm}
\noindent \emph{Step 2: choice of $k$.} The polynomial $(P^*P)^{2k}$ has degree at most $4kq$ and coefficient sum $\norm{(P^*P)^{2k}}_{\mathrm{coef}}\leq\norm{P}_{\mathrm{coef}}^{4k}$. Thus Lemma~\ref{lem:compare} provides a constant $K$, depending only on $P$, with
\[
 \big|h_n(b_n^{2k})-\tau_\infty(b^{2k})\big|\leq\frac{K^{2k}}n\qquad(k,n\geq1).
\]
Enlarging $K$, we may assume that $K\geq e\beta$. Let $k=\lfloor\gamma\log n\rfloor$ with $\gamma=1/(4\log(K/\beta))$. Then $(K/\beta)^{2k}\leq n^{1/2}$, so the right-hand side is at most $\beta^{2k}n^{-1/2}$. Since $\rho_k=O((\log n)^3)$, for large $n$ we have $k\geq1$ and $n^{-1/2}\leq1/(2\rho_k)$.

\vspace{0.2cm}
\noindent \emph{Step 3: conclusion.} For such $n$, \eqref{eq:sandwich} and Step 2 give
\[
 \norm{b_n}^{2k}\leq\rho_k\big(\beta^{2k}+\beta^{2k}n^{-1/2}\big)\leq2\rho_k\beta^{2k},
 \qquad
 \norm{b_n}^{2k}\geq\frac{\beta^{2k}}{\rho_k}-\frac{\beta^{2k}}{n^{1/2}}\geq\frac{\beta^{2k}}{2\rho_k}.
\]
Taking logarithms,
\[
 \big|\log\norm{b_n}-\log\beta\big|\leq\frac{\log(2\rho_k)}{2k}=O\Big(\frac{\log\log n}{\log n}\Big).
\]
Since $\norm{P(X_n)}=\norm{b_n}^{1/2}$ and $\norm{P(c)}=\beta^{1/2}$, the claim follows by exponentiating.
\end{proof}

\vspace{0.2cm}
\noindent The logarithmic rate comes from the method, since Lemma~\ref{lem:compare} is only useful for moments of order $O(\log n)$. Two examples suggest that the true order is a power of $n$.

\begin{remark}[Degree one]\label{rem:deg1}
\begin{enumerate}
\item By Corollary~\ref{cor:exact}, $\norm{X_{n,p}}=2\sqrt{1-n^{-2}}=\norm{c_p}-n^{-2}+O(n^{-4})$.
\item Let $P=x_1+x_1^*+x_2+x_2^*$. Then $P(c)$ is semicircular of variance $4$, so $\norm{P(c)}=4$. On the other hand, $nP(X_n)$ is a sum of $n^2$ free copies of $v+v^*+v^2+(v^*)^2$, where $v$ is a Haar unitary, and its norm can be computed numerically by subordination. For $n=32,64,128$ the values of $n\big(\norm{P(X_n)}-4\big)$ are $1.480$, $1.490$, $1.495$. This is numerical evidence and not a proof, but it indicates that a rate better than $1/n$ cannot hold in general, and that the norms may approach their limit from above.
\end{enumerate}
\end{remark}

\begin{conjecture}\label{conj:rate}
 For every $*$-polynomial $P$, $\big|\norm{P(X_n)}-\norm{P(c)}\big|=O_P(1/n)$.
\end{conjecture}

\begin{remark}
The polynomial method of \cite{CGVTvH,CGV2} is a natural approach to a rate of the form $n^{-\gamma}$. One of its main inputs is available here: by \eqref{eq:Xcumul}, $h_n\big(f(P(X_n))\big)$ is a polynomial in $1/n$ for every polynomial $f$. However, $h_n$ is not a normalized matrix trace, so a small value of $h_n(f(P(X_n)))$ does not by itself exclude spectrum from the support of $f$. Rapid decay may provide a substitute, but we have not carried this out.
\end{remark}

\section*{Provenance and Use of AI tools}
Generative AI tools were used in the course of this work. The questions and initial ideas involved were conceived by the authors.  ChatGPT (OpenAI) was used to refine ideas and the presentation in Sections~\ref{sec:model} and~\ref{sec:circular}. Claude (Anthropic) was used to edit and reorganize the text, to check references and arguments, to draft parts of the paper, including statements and proofs in Sections~\ref{sec:matrix} and~\ref{sec:rates}, and to write the code for the numerical computations. The authors have reviewed and verified the contents of the paper and take full responsibility for it.

\begin{acknowledgements}
AKU gratefully acknowledges the financial support received through the Faculty Start-up Grant provided by the Indian Institute of Science Education and Research, Bhopal, which supported the conduct of this work. M.M. would like to express his sincere gratitude to Prof. Issan, Prof. Vijay, Prof. Manjunath, Prof. Prahlad, and Prof. Priyanka, Prof. B V Rao for their valuable guidance, support, and encouragement. M.M. is also grateful to the Indian Institute of Science Education and Research (IISER), Bhopal, for providing him with the Institute Postdoctoral Fellowship (IPDF) and the opportunity to carry out his research.
\end{acknowledgements}

\bigskip
\noindent\textbf{Amudhan Krishnaswamy-Usha}\par
Department of Mathematics, Indian Institute of Science Education and Research Bhopal, Bhopal Bypass Road, Bhauri, Bhopal, Madhya Pradesh 462066, India.\par
\emph{Email:} \href{mailto:amudhan@iiserb.ac.in}{amudhan@iiserb.ac.in}

\medskip
\noindent\textbf{Malay Mandal}\par
Indian Institute of Science Education and Research Bhopal, Bhopal, Madhya Pradesh 462066, India.\par
\emph{Email:} \href{mailto:malay10mandal@gmail.com/ malay8212@iiserb.ac.in}{malay10mandal@gmail.com/ malay8212@iiserb.ac.in}

\begin{thebibliography}{99}
\bibitem{AO}
C. A. Akemann and P. A. Ostrand, \emph{Computing norms in group $C^*$-algebras}, Amer. J. Math. \textbf{98} (1976), 1015--1047.
\bibitem{ANV}
O. Arizmendi, I. Nechita and C. Vargas, \emph{On the asymptotic distribution of block-modified random matrices}, J. Math. Phys. \textbf{57} (2016), no. 1, 015216; arXiv:1508.05732.
\bibitem{Bar}
I. Baraquin, \emph{Stochastic aspects of the unitary dual group}, C. R. Math. Acad. Sci. Paris \textbf{357} (2019), 450--454.
\bibitem{Brown}
L. G. Brown, \emph{Ext of certain free product $C^*$-algebras}, J. Operator Theory \textbf{6} (1981), 135--141.
\bibitem{BDF}
L. G. Brown, R. G. Douglas and P. A. Fillmore, \emph{Extensions of $C^*$-algebras and $K$-homology}, Ann. of Math. (2) \textbf{105} (1977), 265--324.
\bibitem{BrownQD}
N. P. Brown, \emph{On quasidiagonal $C^*$-algebras}, in Operator Algebras and Applications, Adv. Stud. Pure Math. \textbf{38}, Math. Soc. Japan, Tokyo, 2004, 19--64; arXiv:math/0008181.
\bibitem{BrownIM}
N. P. Brown, \emph{Invariant means and finite representation theory of $C^*$-algebras}, Mem. Amer. Math. Soc. \textbf{184} (2006), no. 865; arXiv:math/0304009.
\bibitem{BO}
N. P. Brown and N. Ozawa, \emph{$C^*$-algebras and finite-dimensional approximations}, Graduate Studies in Mathematics \textbf{88}, American Mathematical Society, 2008.
\bibitem{CasC}
M. Caspers and E. Chen, \emph{Strongly convergent matrix models for $q$-Gaussian algebras}, arXiv:2607.15100 (2026).
\bibitem{CU}
G. C\'ebron and M. Ulrich, \emph{Haar states and L\'evy processes on the unitary dual group}, J. Funct. Anal. \textbf{270} (2016), 2769--2811.
\bibitem{CGV2}
C.-F. Chen, J. Garza-Vargas and R. van Handel, \emph{A new approach to strong convergence II. The classical ensembles}, Geom. Funct. Anal. \textbf{36} (2026), no. 3, 831--890; arXiv:2412.00593.
\bibitem{CGVTvH}
C.-F. Chen, J. Garza-Vargas, J. A. Tropp and R. van Handel, \emph{A new approach to strong convergence}, Ann. of Math. (2) \textbf{203} (2026), no. 2, 555--602.
\bibitem{CE}
M. D. Choi and E. G. Effros, \emph{The completely positive lifting problem for $C^*$-algebras}, Ann. of Math. (2) \textbf{104} (1976), 585--609.
\bibitem{CM}
B. Collins and C. Male, \emph{The strong asymptotic freeness of Haar and deterministic matrices}, Ann. Sci. \'Ecole Norm. Sup. (4) \textbf{47} (2014), 147--163.
\bibitem{Con}
A. Connes, \emph{Classification of injective factors. Cases $II_1$, $II_\infty$, $III_\lambda$, $\lambda\neq1$}, Ann. of Math. (2) \textbf{104} (1976), 73--115.
\bibitem{DykM}
K. J. Dykema, \emph{On certain free product factors via an extended matrix model}, J. Funct. Anal. \textbf{112} (1993), 31--60; arXiv:funct-an/9211011.
\bibitem{DykFaith}
K. J. Dykema, \emph{Faithfulness of free product states}, J. Funct. Anal. \textbf{154} (1998), 323--329.
\bibitem{DykEx}
K. J. Dykema, \emph{Exactness of reduced amalgamated free product $C^*$-algebras}, Forum Math. \textbf{16} (2004), 161--180.
\bibitem{DR}
K. J. Dykema and M. R\o rdam, \emph{Projections in free product $C^*$-algebras}, Geom. Funct. Anal. \textbf{8} (1998), no. 1, 1--16; arXiv:funct-an/9702016.
\bibitem{FMP}
P. Fima, M. Mandal and I. Patri, \emph{Operator algebras of universal quantum homomorphisms}, arXiv:2411.19199 (2024). The theorem numbers used here refer to version 1.
\bibitem{Haa}
U. Haagerup, \emph{An example of a nonnuclear $C^*$-algebra, which has the metric approximation property}, Invent. Math. \textbf{50} (1978/79), 279--293.
\bibitem{HT}
U. Haagerup and S. Thorbj\o rnsen, \emph{A new application of random matrices: $\Ext(C_r^*(\mathbb F_2))$ is not a group}, Ann. of Math. (2) \textbf{162} (2005), 711--775.
\bibitem{HLSW}
D. Hadwin, J. Li, J. Shen and L. Wang, \emph{Reduced free products of unital AH algebras and Blackadar and Kirchberg's MF algebras}, J. Operator Theory \textbf{68} (2012), 275--302; arXiv:0812.0189.
\bibitem{Male}
C. Male, \emph{The norm of polynomials in large random and deterministic matrices}, with an appendix by D. Shlyakhtenko, Probab. Theory Related Fields \textbf{154} (2012), 477--532; arXiv:1004.4155.
\bibitem{McC}
K. McClanahan, \emph{$C^*$-algebras generated by elements of a unitary matrix}, J. Funct. Anal. \textbf{107} (1992), 439--457.
\bibitem{Miy}
A. Miyagawa, \emph{A short note on strong convergence of $q$-Gaussians}, Internat. J. Math. \textbf{34} (2023), no. 14, 2350087.
\bibitem{NS}
A. Nica and R. Speicher, \emph{Lectures on the combinatorics of free probability}, London Mathematical Society Lecture Note Series \textbf{335}, Cambridge University Press, 2006.
\bibitem{Par}
F. Parraud, \emph{On the operator norm of non-commutative polynomials in deterministic matrices and iid Haar unitary matrices}, Probab. Theory Related Fields \textbf{182} (2022), 751--806; arXiv:2005.13834.
\bibitem{ParT}
F. Parraud, \emph{The spectrum of a tensor of random and deterministic matrices}, arXiv:2410.04481 (2024).
\bibitem{Pis}
G. Pisier, \emph{Strong convergence for reduced free products}, Infin. Dimens. Anal. Quantum Probab. Relat. Top. \textbf{19} (2016), no. 2, 1650008; arXiv:1203.3186.
\bibitem{Rob}
L. Robert, \emph{Selfless $C^*$-algebras}, Adv. Math. \textbf{478} (2025), 110409; arXiv:2309.14188.
\bibitem{vH}
R. van Handel, \emph{The strong convergence phenomenon}, arXiv:2507.00346 (2025).
\bibitem{Wer}
R. F. Werner, \emph{All teleportation and dense coding schemes}, J. Phys. A \textbf{34} (2001), no. 35, 7081--7094; arXiv:quant-ph/0003070.
\end{thebibliography}
\end{document}